\documentclass[11pt,a4paper]{article}
\usepackage[hmargin=25mm,vmargin=24mm]{geometry}
\usepackage[T1]{fontenc}
\usepackage{amsmath,amsthm,newtxtext,newtxmath,microtype}
\usepackage[hidelinks]{hyperref}
\hypersetup{pdftitle={Matrix-Product Factorization of Random Graphs},
  pdfauthor={Mohammad Parsa Elahimanesh}}
\newtheorem{theorem}{Theorem}
\newtheorem{corollary}[theorem]{Corollary}
\newcommand{\dd}{\deg}

\begin{document}
\begin{center}
  {\LARGE Matrix-Product Factorization of Random Graphs\par}
  \medskip
  {\large Mohammad Parsa Elahimanesh\par}
  \smallskip
  {\small Sharif University of Technology, Tehran, Iran\\
  \href{mailto:m.p.elahimanesh@gmail.com}{\texttt{m.p.elahimanesh@gmail.com}}\par}
\end{center}
\begin{abstract}
For every fixed $0<p<1$, the probability that the adjacency matrix of $G(n,p)$ is a product of two adjacency matrices of simple graphs is $\exp(-\Theta_p(n^2))$. We use commutativity of the factors to derive independent constraints on the edges. With high probability, the largest factorable induced subgraph has order $\Theta_p(\log n)$, and every induced subgraph on $k\ge C_p\log n$ vertices requires $\Omega_p(k^2)$ edge edits to become factorable, for some constant $C_p>0$.
\end{abstract}

A finite simple graph $G$ is \emph{factorable} if $A(G)=A(H)A(K)$ for two simple graphs $H,K$ on $V(G)$, where $A(X)$ denotes the adjacency matrix of $X$. We write $G=HK$.

Prasad et al.~\cite{Prasad} introduced the matrix product of graphs. Work on exact factorization covers prime graphs~\cite{AEM}, spectral methods~\cite{AFHMW}, association schemes~\cite{HMs}, Cayley graphs~\cite{HMc}, and infinite graphs~\cite{MRS}. Maghsoudi et al.~\cite{MMSep} introduced an approximate version.

Maghsoudi, Miraftab, and Suda~\cite[Table~1]{MMS} asked whether the Erd\H{o}s--R\'enyi graph $G(n,p)$ is factorable. In the \href{https://arxiv.org/abs/2612.17585v1}{first version of this paper}, we used the uniqueness of the maximum degree to prove that the probability of factorability tends to zero for fixed $0<p<1$. We now show that it decays exponentially in $n^2$.

\begin{theorem}\label{main}
For every fixed $0<p<1$, $\Pr(G(n,p)\text{ is factorable})=\exp(-\Theta_p(n^2))$.
\end{theorem}

\begin{proof}
\setlength{\abovedisplayskip}{4pt}
\setlength{\belowdisplayskip}{4pt}
The edgeless graph gives the lower bound $(1-p)^{\binom n2}$. For the upper bound, let $G\sim G(n,p)$, $M=\binom n2$, and $r=\max\{p,1-p\}$. Fix a sufficiently large integer $D=D(p)$.

Each pair of factors determines at most one graph, which occurs with probability at most $r^M$. Thus the probability of a factorization with at most $n^2/D$ edges in each factor is at most
\begin{equation}\label{sparse}
  r^M\left(\sum_{0\le j\le n^2/D}\binom Mj\right)^2
    \le r^M(eD)^{2n^2/D}=\exp(-\Omega_p(n^2)).
\end{equation}
Indeed, the sum is at most $D^{n^2/D}(1+1/D)^M$ by the binomial theorem, and $\log(eD)/D\to0$.

Since $A(G)$ is symmetric, $A(H)$ and $A(K)$ commute in any factorization $G=HK$. Thus each commutes with $A(G)$, and in the remaining case we may assume $|E(K)|>n^2/D$.

Let $T=\{v:\dd_K(v)\ge n/D\}$. Since $2|E(K)|\le n|T|+n^2/D$, we have $|T|>n/D$. By Prasad et al.~\cite[Corollary~2 and Theorem~7]{Prasad}, the endpoints of every $H$-edge have equal degree in $K$, and $\dd_G(v)=\dd_H(v)\dd_K(v)$ for every vertex $v$. Hence no $H$-edge leaves $T$ and $\Delta(H[T])\le D$.

Greedily choose $s=\lfloor n/(D(1+D^2))\rfloor$ vertices $v_i\in T$ with pairwise disjoint closed $H$-neighborhoods $B_i$. Each choice excludes at most $1+D^2$ vertices within distance two in $H$. Set $S_i=N_H(v_i)=B_i\setminus\{v_i\}$.

For $i<j$, compare the $(v_i,v_j)$-entries of $A(H)A(G)=A(G)A(H)$. Row $v_i$ of $A(H)$ has ones exactly on $S_i$, and column $v_j$ has ones exactly on $S_j$. Thus
\[
  \sum_{x\in S_i} A(G)_{xv_j}
  = \sum_{x\in V(G)} A(H)_{v_i x} A(G)_{xv_j}
  = \sum_{y\in V(G)} A(G)_{v_i y} A(H)_{yv_j}
  = \sum_{y\in S_j} A(G)_{v_i y}.
\]

Fix a candidate family of disjoint sets $B_i$ and centers $v_i$ before exposing $G$. If both $S_i$ and $S_j$ are nonempty, the two outer sums involve distinct independent edge indicators. Conditioning on all but one shows that the equality holds with probability at most $r$. If either set is empty, its center must be isolated in $G$, so we require $A(G)_{v_i v_j}=0$, an event of probability $1-p\le r$.

The $\binom s2$ constraints use disjoint edge sets and are independent. Encode each $B_i$ by listing its center first, then its other vertices, repeating the center to fill $D+1$ positions. There are at most $n^{(D+1)s}\le n^n$ choices. Since $s=\Theta_p(n)$ and $r<1$, a union bound gives
\[
  n^n r^{\binom s2}
  =\exp\left(n\log n+\tbinom s2\log r\right)
  =\exp\left(n\log n-\Theta_p(n^2)\right)
  =\exp(-\Omega_p(n^2)).
\]
The last equality uses $n\log n=o(n^2)$. Together with~\eqref{sparse}, this proves the theorem.
\end{proof}

\newpage
\noindent The endpoint cases $p=0$ and $p=1$ will be useful in the proof of Corollary~\ref{induced}. The edgeless graph $E_n=G(n,0)$ satisfies $E_n=E_nH$ for every graph $H$ on the same vertex set. The complete graph $G(n,1)=K_n$ is factorable if and only if $n\equiv1\pmod4$~\cite{MMS}. Moreover, for every pair of positive integers $a,b$ with $n=4ab+1$, $K_n$ factors into a $2a$-regular graph and a $2b$-regular graph~\cite{AEM}.

For an $n$-vertex graph $G$, define its \emph{edit distance to factorability} $d(G)$ as the minimum number of edge additions or deletions needed to make $G$ factorable. Since each edit changes two entries of $A(G)$, $G$ admits an $\varepsilon$-factorization in the sense of~\cite[Definition~1.1]{MMSep} whenever $2d(G)\le\varepsilon n^2$.

\begin{corollary}\label{induced}
For every fixed $0<p<1$, there are constants $C,\eta>0$ such that asymptotically almost surely $G\sim G(n,p)$ has both of the following properties.
\begin{enumerate}\setlength{\itemsep}{2pt}\setlength{\topsep}{3pt}
\item[(i)] The largest factorable induced subgraph of $G$ has order $\Theta_p(\log n)$.
\item[(ii)] Every $U\subseteq V(G)$ with $|U|\ge C\log n$ satisfies $d(G[U])\ge\eta |U|^2$.
\end{enumerate}
\end{corollary}

\begin{proof}
Let $t$ be the largest integer congruent to $1$ modulo $4$ with $4^t\le n$. By the classical Ramsey bound $R(t,t)\le 4^t$, every $n$-vertex graph contains a clique or an independent set of order $t$. Either induces a factorable graph. Since $t=\Theta(\log n)$, this gives the lower bound in~(i). The upper bound follows from~(ii).

Fix a set $U$ of $k$ vertices. Since $G[U]\sim G(k,p)$, Theorem~\ref{main} gives $\Pr(G[U]\text{ is factorable})\le e^{-ck^2}$ for some $c=c(p)>0$ and all large $k$. Put $q=\max\{p/(1-p),(1-p)/p\}$. Two labeled graphs differing on $j$ pairs have probabilities within a factor of $q^j$ of each other. Toggling adjacency on $j$ prescribed pairs permutes the graphs on $U$, so the probability that these edits yield a factorable graph is at most $q^j e^{-ck^2}$.

Choose $0<\eta<1$ such that $\eta\log(eq/\eta)<c/2$. By the binomial theorem,
\[
  \sum_{0\le j\le\eta k^2}\binom{\tbinom k2}{j}q^j
  \le (q/\eta)^{\eta k^2}(1+\eta)^{\binom k2}
  \le (eq/\eta)^{\eta k^2}<e^{ck^2/2}.
\]
A union bound over the edits gives $\Pr(d(G[U])\le\eta k^2)\le e^{-ck^2/2}$. Taking $C>4/c$ and summing over the vertex sets, we find that the probability of any exception to~(ii) is at most
\[
  \sum_{k\ge C\log n}\binom nk e^{-ck^2/2}
  \le\sum_{k\ge C\log n}e^{-ck^2/4}=o(1).\qedhere
\]
\end{proof}

\noindent\textbf{Acknowledgment.} The author made substantial use of ChatGPT in developing the ideas and proofs presented in this paper.


\begingroup\small\begin{thebibliography}{9}
\setlength{\itemsep}{2pt}
\bibitem{AEM} S. Akbari, M. P. Elahimanesh, and B. Miraftab, \href{https://arxiv.org/abs/2512.24864}{On prime matrix product factorizations}, \emph{Discrete Mathematics} \textbf{350} (2027), no.~4, article 115560.
\bibitem{AFHMW} S. Akbari, Y.-Z. Fan, F.-T. Hu, B. Miraftab, and Y. Wang, \href{https://doi.org/10.1016/j.laa.2025.01.005}{Spectral methods for matrix product factorization}, \emph{Linear Algebra and its Applications} \textbf{709} (2025), pp.~111--123.
\bibitem{HMs} A. W. Herman and B. Miraftab, \href{https://doi.org/10.1515/spma-2025-0068}{On matrix product factorization in association schemes}, \emph{Special Matrices} \textbf{14} (2026), no.~1, article 20250068.
\bibitem{HMc} A. W. Herman and B. Miraftab, \href{https://doi.org/10.1016/j.dam.2026.09.037}{On matrix product factorization of Cayley graphs}, \emph{Discrete Applied Mathematics} \textbf{396} (2027), pp.~366--382.
\bibitem{MMSep} F. Maghsoudi, B. Miraftab, and S. Suda, On $\varepsilon$-matrix product factorization of graphs, preprint (2026), \href{https://arxiv.org/abs/2607.27407}{arXiv:2607.27407}.
\bibitem{MMS} F. Maghsoudi, B. Miraftab, and S. Suda, \href{https://doi.org/10.1007/s10801-024-01377-0}{On matrix product factorization of graphs}, \emph{Journal of Algebraic Combinatorics} \textbf{61} (2025), article 12.
\bibitem{MRS} B. Miraftab, H. Radjavi, and S. Suda, \href{https://doi.org/10.1016/j.laa.2025.09.011}{On the factorability of infinite graphs}, \emph{Linear Algebra and its Applications} \textbf{728} (2026), pp.~409--418.
\bibitem{Prasad} K. Manjunatha Prasad, G. Sudhakara, H. S. Sujatha, and M. Vinay, \href{https://doi.org/10.1007/978-81-322-1053-5_4}{Matrix product of graphs}, in \emph{Combinatorial Matrix Theory and Generalized Inverses of Matrices}, Springer, New Delhi, 2013, pp.~41--55.
\end{thebibliography}\endgroup
\end{document}